\documentclass[hidelinks]{amsart}
\usepackage{graphicx}
\usepackage{bbm}
\usepackage{hyperref}
\usepackage{amsthm}
\usepackage{thm-restate}
\usepackage{amssymb}
\usepackage{amsmath}
\usepackage{cleveref}
\usepackage{comment}
\usepackage{xcolor}
\usepackage[shortlabels]{enumitem}
\usepackage{listings}
\usepackage{blkarray}
\usepackage{lmodern}
\usepackage[english]{babel}
\usepackage{float}
\usepackage{tikz}

\newtheorem{theorem}{Theorem}

\newtheorem{lemma}{Lemma}

\newtheorem{claim}{Claim}

\newtheorem{conjecture}{Conjecture}

\theoremstyle{definition}

\newcommand{\Cay}{\mathrm{Cay}}
\newcommand{\dist}{\operatorname{d_U}}
\newcommand{\diam}{\operatorname{diam}}
\newcommand{\vol}{\operatorname{vol}}

\newcommand{\sep}{\operatorname{sep}}

\newcommand{\Prob}{\mathbb{P}}

\title{Thick embeddings in polynomial growth groups and symmetric spaces}

\author{Rajko Nenadov}
\address{Rajko Nenadov, School of Mathematics and Statistics, University of Canterbury, New Zealand}
\email{rajko.nenadov@canterbury.ac.nz}

\author{Jeroen Schillewaert}
\address{Jeroen Schillewaert\\ Department of Mathematics, University of Auckland, New Zealand}
\email{j.schillewaert@auckland.ac.nz}

\date{}

\begin{document}

\begin{abstract}
Let $\Gamma$ be a compactly generated, locally compact second countable
group of polynomial growth degree $p\ge3$, and fix a compact symmetric
generating neighbourhood $U$. For every fixed positive integer $t$,
every $n$-vertex graph of bounded degree admits a $t$-thick map into
$\operatorname{Cay}(\Gamma,U)$ of diameter $O(D)$ whose image uses
$O(nD)$ vertices, where
$D=n^{1/(p-1)}(\log n)^{1/(p-2)}$.
For Cayley graphs of finitely generated groups in this class, this
gives the volume bound predicted by Benjamini up to a logarithmic
factor. We obtain the same diameter bound for thick topological
embeddings into connected Lie groups of polynomial growth degree
$p\ge3$, partially answering a question of Barrett and Hume.
Applying this result to horospheres gives an upper bound on the
worst-case embedding volume for symmetric spaces with a non-real
rank-one noncompact factor, matching the lower bound of Barrett
and Hume up to a logarithmic factor. This generalises the work of Kolmogorov--Barzdin and  Gromov--Guth on thick embeddings in Euclidean spaces.
\end{abstract}

\maketitle
\section{Introduction}

Throughout the paper, we identify a simplicial complex with its geometric realisation, equipped with the weak topology. A \emph{map} means a \emph{continuous function}, and an \emph{embedding} means a \emph{topological embedding}. When $G$ and $H$ are graphs, a map $f\colon G\to H$ is understood as a continuous map between the underlying simplicial complexes that sends every vertex of $G$ to a vertex of $H$ and every edge of $G$ to a path in $H$. Given a simplicial complex $G$ and a metric space $X$, we say that a map $f\colon G \to X$ is \emph{$t$-thick} if
$$
    d_X\bigl(f(\sigma),f(\sigma')\bigr)\geq t
$$
whenever $\sigma$ and $\sigma'$ are disjoint simplices of $G$, i.e.~share no vertex. A $t$-thick map that is also a topological embedding will be called a \emph{$t$-thick embedding}. When $G$ is a graph, thickness means that the images of each of the following pairs are at distance at least $t$: two distinct vertices, a vertex and an edge not incident to it, and two disjoint edges. We are interested in thick maps and embeddings of small diameter, where
$$
    \diam(f) := \sup_{x, y \in G} d_X(f(x), f(y)).  
$$
If $X$ is equipped with a measure $\mu$, we define the $\delta$-volume, for $\delta > 0$, as
$$
    \vol_\delta(f) = \mu(\{x \in X : d_X(x, f(G)) \le \delta\}).
$$
We define the $s$-neighbourhood of $A$ as
\[N_s^X(A) = \{x\in X:d_X(x,A)\leq s\}.\]

The study of thick embeddings goes back to the work of Kolmogorov and Barzdin \cite{KB93}, who proved that every $n$-vertex graph of bounded degree
admits a $1$-thick topological embedding into a ball of radius $O(n^{1/2})$ in
$\mathbb R^3$. They also proved that such a bound is, in general, best possible, by showing that expander graphs require diameter
$\Omega(n^{1/2})$ and volume $\Omega(n^{3/2})$.  Gromov and Guth \cite{GG12} subsequently extended this result to simplicial complexes and higher-dimensional Euclidean spaces. 
Barrett and Hume \cite{BH} initiated the corresponding study for
symmetric spaces. In the rank-one case, their lower bounds involve the
conformal dimension of the boundary of the noncompact factor. Our
upper bound for non-real rank-one factors differs from their lower
bound by at most a logarithmic factor. Theorem~\ref{thm:symmetricspaces} gives the resulting bounds
for each of the symmetric spaces and thickness parameters under
consideration.

Beyond their intrinsic interest, thick embeddings have found applications in other areas. One prominent example is the work of Chambers, Dotterrer, Manin and Weinberger \cite{chamber18jams} on Gromov's conjecture concerning the complexity of null-cobordisms of smooth manifolds \cite{Gromov1999}.

\subsection{Thick maps in Cayley graphs}

A natural approach to thick embedding problems is to discretise the target
space. This perspective appears in the work of Barrett and Hume
\cite{BH} through their notion of coarse wirings, and Kalifa
\cite{Kalifa2025} subsequently used coarse wirings to obtain a thick embedding theorem for the discrete Heisenberg group. We adopt the convention that $0\in \mathbb{N}$. For a group
$\Gamma$ and a symmetric generating neighbourhood $U$ of the identity $1_\Gamma$, we define the associated word metric 
$$
    d_U(x,y)=\min\{m\in\mathbb N:y\in xU^m\}.
$$
This naturally leads to the notion of Cayley graphs.

Given a group $\Gamma$ and a symmetric $U \subseteq \Gamma$ (that is, $U^{-1} = U$), the \emph{Cayley graph $\Cay(\Gamma, U)$} is the graph with vertex set $\Gamma$ and edge set
$$
    \bigl\{ \{x, y \} : x, y \in \Gamma, \; x \neq y \text{ and } y \in xU \bigr\}.
$$
Note that the definition of the edge set is unambiguous due to the assumption that $U$ is symmetric.

To motivate our main result, we state the version of Benjamini's
conjecture that allows a polylogarithmic factor, as discussed
by Kalifa~\cite{Kalifa2025}.

\begin{conjecture} \label{conj:benjamini}
Let $\Delta\geq 3$, and let $Y$ be a locally finite, non-planar, transitive
graph satisfying $\sep_Y(N)\simeq N^\alpha$, for some $\alpha\in(0,1]$. Then every $n$-vertex graph of maximum degree at most $\Delta$ admits a $1$-thick map into \(Y\) of volume
$$
    O_{\Delta, Y}\left( n^{1/\alpha} \log(n)^{\beta} \right),
$$
for some constant $\beta > 0$,  where the geometric realisation of $Y$ is equipped with its usual length measure, assigning length one to every edge.
\end{conjecture}

Informally speaking, $\sep_Y(N)$ is the maximum, over subgraphs of $Y$ with at most $N$ vertices, of the minimum cardinality of a balanced
vertex separator. This notion was introduced by Benjamini, Schramm and Tim\'ar \cite{BST12}. Here, a \(1\)-thick map is not required to be
injective; in particular, the images of two incident edges may overlap away from the image of their common endpoint. If $Y$ is a Cayley graph of a finitely generated group of polynomial growth degree $p\geq 3$, then
$$
    \sep_Y(N)\simeq N^{(p-1)/p};
$$
see \cite[Proposition~3 and Theorem~7]{HumeMackayTessera2020}. Thus Conjecture~1 predicts volume $n^{p/(p-1)}$, up to logarithmic factors. Our main theorem confirms this prediction.

For a map $f : G \to H$, where $G$ and $H$ are graphs, we write $V_f = f(G) \cap V(H)$ for the set of vertices of $H$ used by the images of the vertices and edges of $G$. 

If $H$ has maximum degree $D_H<\infty$ and no isolated vertices, then
\[
       \tfrac12|V_f|\le \operatorname{vol}_1(f)\le D_H|V_f|.
\]
Indeed, up to a set of length zero the unit neighbourhood is the union
of the edges with at least one endpoint in $V_f$. Each such edge has
length one and is counted at most twice by its endpoints. We use
$|V_f|$ because it also gives a finite quantity for our maps when the
Cayley graph has infinite degree.

Throughout \emph{l.c.s.c.} means locally compact, second countable and Hausdorff.

\begin{theorem}
\label{thm:main}
Let $\Gamma$ be a unimodular l.c.s.c.\ compactly generated group with Haar measure $\mu$.
Suppose $U\subseteq\Gamma$ is a compact symmetric generating neighbourhood of
the identity, with $\mu$ normalised so that $\mu(U)=1$. Furthermore, suppose that there are
$C>0$ and an integer $p \ge 3$ such that
$$
    C^{-1}m^p\leq \mu(U^m)\leq Cm^p \qquad\text{for every integer }m \ge 1.
$$
Let $\Delta,t\in\mathbb N$, $t \ge 1$, and let $G$ be an $n$-vertex graph of maximum degree at most $\Delta$, for $n \ge 2$. There exists a constant
$K=K(\Delta,t,C,p)$ such that $G$ admits a $t$-thick map $f: G \to \Cay(\Gamma,U)$ with
$$
    \diam(f) \le D \quad \text{ and } \quad |V_f| \le K n D,
$$
where
$$
    D = K n^{1/(p-1)} \log(n)^{1/(p-2)}.
$$
\end{theorem}

The polynomial upper bound already implies unimodularity
\cite{Guivarch73,Breuillard2014}. We state this property explicitly
because the estimate in Lemma~2 uses invariance of Haar measure under
right translation.

For every fixed Cayley graph $Y$ of a finitely generated group of
polynomial growth degree $p\ge3$, formed with a finite symmetric
generating set, the theorem gives a $t$-thick map of volume
\[
        O_{\Delta,t,Y}\!\left(n^{p/(p-1)}(\log n)^{1/(p-2)}\right).
\]

Consequently, Theorem \ref{thm:main} verifies Conjecture \ref{conj:benjamini} for Cayley graphs of finitely
generated groups of polynomial growth degree $p \ge 3$. Kalifa \cite{Kalifa2025} previously verified the
conjecture for the discrete Heisenberg group; our result also improves the
logarithmic factor in that case. 

\subsection{Lie groups of polynomial growth and symmetric spaces}

Let $P$ be a connected Lie group of polynomial growth, equipped with a
left-invariant Riemannian metric. For every compact symmetric generating
neighbourhood $U$ of the identity, its Haar measure satisfies
$\mu(U^m)\asymp m^p$, where $p$ is the growth degree of $P$
\cite{Guivarch73,Breuillard2014}. When $P$ is simply connected and
nilpotent, $p$ can be read from the lower central series of its Lie algebra.
Writing $\mathfrak p_1=\mathfrak p$ and
$\mathfrak p_{j+1}=[\mathfrak p,\mathfrak p_j]$, the
Bass--Guivarc'h formula gives
\[
   p=\sum_{j\ge1}j\dim(\mathfrak p_j/\mathfrak p_{j+1}).
\]
For example, the real Heisenberg group $H_3(\mathbb R)$ has two
directions of weight one and one of weight two. Its manifold dimension
is three and its growth degree is four. The volume bound below is
therefore $O(n^{4/3}(\log n)^{1/2})$ in this example. For a general
connected Lie group of polynomial growth the same formula applies to
the associated graded nilpotent Lie algebra \cite{Breuillard2014}.
To pass from Theorem~\ref{thm:main} to an embedding in $P$, we realise each Cayley edge by a Riemannian geodesic and perturb the resulting map to an embedding.

\begin{theorem} \label{thm:Lie}

Let $P$ be a connected Lie group with growth degree $p \ge 3$, equipped with a left-invariant Riemannian metric $d$ and a Haar measure $\mu$ normalised so $\mu(\overline{B_d(1_P,1)}) = 1$. For every $\Delta\in\mathbb N$, $t>0$, and $s>0$, there is a constant $K=K(P,\Delta,t,s)$ such that
every $n$-vertex graph $G$ of maximum degree at most $\Delta$, $n \ge 2$, admits a
$t$-thick embedding $f: G \to (P,d)$ with
$$
    \diam(f) \le D \quad \text{ and } \quad \vol_s(f) \le K n D,
$$
where
$$
    D = Kn^{1/(p-1)} \log(n)^{1/(p-2)},
$$
and where $\vol_s$ is computed with respect to $\mu$.
\end{theorem}

Recall that every finitely generated group of polynomial growth is virtually nilpotent, by Gromov's theorem \cite{Gromov81}. By the work of Guivarc'h~\cite{Guivarch73} and Jenkins~\cite{Jenkins1973}, connected Lie groups of polynomial growth are amenable, unimodular, and solvable-by-compact; see also Breuillard's exposition~\cite[p.~2]{Breuillard2014}. However, there exist connected Lie groups of polynomial growth that are not virtually nilpotent, e.g., $\mathrm{SO}(3)\times H_3(\mathbb{R})$, where $H_3(\mathbb{R})$ is the real Heisenberg group; the obstruction is the presence of the non-nilpotent compact factor $\mathrm{SO}(3)$.

For each fixed connected nilpotent Lie group of growth degree $p\ge3$,
Theorem~B gives the diameter bound sought by Barrett and Hume
\cite[Question~7.1]{BH} up to the factor $(\log n)^{1/(p-2)}$, with
constants depending on the metric group. The application motivating
their question concerns horospheres. Let $L$ be a horosphere in
$\mathbb H_{\mathbb F}^{q}$ and put $Q=(q+1)\dim_{\mathbb R}\mathbb F-2$.
The nilpotent horospherical group acts simply transitively on $L$ and
has growth degree $Q$, which is also the conformal dimension of
$\partial_\infty\mathbb H_{\mathbb F}^{q}$
\cite{Goldman1999,Heintze1974,Pansu1989}. Hence
$\mathbb R^r\times L$, with its intrinsic Riemannian metric, has
growth degree $p=r+Q$. Applying Theorem~\ref{thm:Lie} inside this product supplies the upper bound for non-real rank-one factors in Theorem~\ref{thm:symmetricspaces}.

\begin{theorem}\label{thm:symmetricspaces}
Let $X$ be a simply connected symmetric space and let $\Delta \ge 3$ be an integer. By the de Rham decomposition theorem \cite[Ch.~V, \S4]{Helgason1978}, $X$ splits as $X=K\times\mathbb R^r\times N$, where $K$ is compact, $r\ge0$, and $N$ is of non-compact type, that is, $N$ has no nontrivial compact or Euclidean factor. We assume throughout that $N$ is nontrivial.
For $\varepsilon > 0$, define
$$
\nu_{X,\Delta, \varepsilon}(n):=
\sup_{\substack{|V(G)|\le n\\ \Delta(G)\le \Delta}}
\ \inf_f \operatorname{vol}_1(f),
$$
where the infimum is taken over all $\varepsilon$-thick embeddings
$f:G\to X$, and $\vol_1(f)$ is computed using the Riemannian
volume measure on $X$. Set $\nu_{X, \Delta}(n) := \nu_{X, \Delta, 1}(n)$.
\begin{enumerate}
\item If $N$ has rank at least $2$, then there exists $\varepsilon = \varepsilon(X, \Delta) > 0$ such that $\nu_{X,\Delta, \varepsilon}(n)\simeq n \log(n).$

\item Suppose now that $N$ has rank one. Write  $N=\mathbb{H}_{\mathbb{F}}^{q}$, where
$$
q\ge2 \quad\text{if } \; \mathbb{F}\in\{\mathbb{R},\mathbb{C},\mathbb{H}\},
\qquad
q=2 \quad\text{if }\; \mathbb{F}=\mathbb{O}.
$$
Assume moreover that $r+q\dim_{\mathbb{R}}\mathbb{F}\ge3$. Set
$$
Q=(q+1)\dim_{\mathbb{R}}\mathbb{F}-2
\qquad\text{and}\qquad
p=r+Q.
$$
Then:
\begin{enumerate}
\item If $\mathbb{F}=\mathbb{R}$ and $q\ge3$, then
$$
\nu_{X,\Delta}(n)\simeq n^{p/(p-1)}.
$$

\item If $\mathbb{F}=\mathbb{R}$ and $q=2$, then
$$
\frac{n^{p/(p-1)}}{\log(n)^{1/(p-1)}}
\lesssim
\nu_{X,\Delta}(n)
\lesssim
n^{p/(p-1)}.
$$

\item If $\mathbb{F}\ne\mathbb{R}$, then
$$
n^{p/(p-1)}
\lesssim
\nu_{X,\Delta}(n)
\lesssim
n^{p/(p-1)}\log(n)^{1/(p-2)}.
$$
\end{enumerate}
\end{enumerate}

The constants implicit in \(\lesssim\) and \(\simeq\) may depend on \(X\)
and \(\Delta\).
\end{theorem}

The upper bound in (2.c) follows from Theorem \ref{thm:Lie}. The remaining bounds follow from Barrett and Hume \cite[Theorems 1.4-1.7]{BH}, whose arguments include the sharp Euclidean embedding theorem proved in the appendix of \cite{BH} by Guth and Portnoy; see Section \ref{sec:kb-symmetric} for details. 

\section{Probabilistic estimates}

We use the assumptions of Theorem \ref{thm:main} throughout this section. Namely, $\Gamma$ is a unimodular l.c.s.c.\ compactly generated group and $U$ is a compact symmetric generating neighbourhood of the identity $1_\Gamma$. Let $\mu$ be the Haar measure of $\Gamma$ with $\mu(U) = 1$, and suppose $C > 0$ and $p \in \mathbb{N}$, $p \ge 3$, are such that
$$
    C^{-1} n^p \le \mu(U^n) \le Cn^p
$$
for every integer $n \ge 1$. 

Note that unimodularity follows from polynomial growth. Indeed,
for $g\in\Gamma$, let $a(g)>0$ be the factor by which conjugation by $g$
multiplies left Haar measure. If $a(g)\ne1$, we may replace $g$ by $g^{-1}$
to have $a(g)>1$. Choose $k$ with $g\in U^k$. Then
\[
   a(g)^m\mu(U)=\mu(g^mUg^{-m})
        \le \mu(U^{2km+1})\le C(2km+1)^p,
\]
a contradiction for large $m$. Thus conjugation preserves $\mu$.
Together with left invariance this gives right invariance.

We shall also use $\dist(\cdot, \cdot)$ to denote the path metric in $\Cay(\Gamma, U)$, whose restriction to the vertex set coincides with the $U$-word metric defined earlier. 
For two finite Cayley edge paths $P,P'$ (including paths of length zero),
the distance between their geometric realisations equals the distance
between $V(P)$ and $V(P')$. Indeed, if the paths meet in the interior
of an edge they share its endpoints, and a path joining disjoint edge
paths must leave the first and enter the second through vertices.
We will need the lemma below in the proof of Lemma \ref{lemma:point_path} for measure-theoretic reasons.

\begin{lemma} \label{lemma:geodesic}
    Let $U^0=S_0=\{1_\Gamma\}$ and let $S_k = U^k \setminus U^{k-1}$ for $k\geq 1$. For every $m \in \mathbb{N}, m\neq 0$ there exist Borel measurable maps $g_i^m : S_m \to S_i$, $0 \le i \le m$, such that for every $q\in S_m$ the path $\gamma_q = (g_0^m(q), g_1^m(q), \ldots, g_m^m(q))$ is a geodesic from $1_\Gamma$ to $q$ in $\Cay(\Gamma, U)$.
\end{lemma}
\begin{proof}
We first show that for each $m \geq 2$ there is a Borel measurable map $s_m : S_m \to U^{m-1}$ with $s_m(q)^{-1}q \in U$ for all $q \in S_m$ (for $m=1$ set $s_1 \equiv 1_\Gamma$).
Let $P = \{(q,x) \in S_m \times U^{m-1} : q^{-1}x \in U\}$. Since $U$ is closed and $(q,x) \mapsto q^{-1}x$ is continuous, $P$ is closed in $S_m \times U^{m-1}$, hence Borel, and each fiber $P_q = U^{m-1} \cap qU$ is compact. Moreover $P_q \neq \emptyset$: writing $q = u_1 \cdots u_m$ with $u_j \in U$, the element $x = u_1 \cdots u_{m-1} \in U^{m-1}$ satisfies $q^{-1}x = u_m^{-1} \in U$ by symmetry of $U$. Hence $\pi_{S_m}(P) = S_m$.

Since $\Gamma$ is second countable, Hausdorff, and locally compact, it is metrisable by the Birkhoff--Kakutani theorem \cite[\S 8.3]{HewittRoss1979},
and a locally compact, second countable, metrisable space is
$\sigma$-compact and completely metrisable, hence Polish. Since $U$ is
compact, so is $U^{m-1}$, and a compact metrisable space is complete,
hence Polish. Since $S_m=U^m\setminus U^{m-1}$ is a difference of two
compact, hence closed, subsets of $\Gamma$, it is Borel in $\Gamma$; as a Borel subset of the Polish space $\Gamma$, $S_m$ is a standard Borel space \cite[Cor.~13.4]{Kechris1995}.

By the Arsenin--Kunugui theorem (see \cite[Theorem 18.18]{Kechris1995}), applied with $X = S_m$ and $Y = U^{m-1}$, there exists a Borel measurable map $s_m : S_m \to U^{m-1}$ with $(q, s_m(q)) \in P$ for all $q \in S_m$, i.e.\ $q^{-1}s_m(q) \in U$. Since $U$ is symmetric,
\[
s_m(q)^{-1}q = (q^{-1}s_m(q))^{-1} \in U.
\]

We next check $s_m(q) \in S_{m-1}$ (trivial for $m=1$). If $m \geq 2$ and $s_m(q) \in U^{m-2}$ for some $q \in S_m$, then $q \in s_m(q)U \subseteq U^{m-1}$, contradicting $S_m \cap U^{m-1} = \emptyset$. Hence $s_m(q) \in S_{m-1}$.

Finally, fix $m \in \mathbb{N}$. Let $g_m^m : S_m \to S_m$ be the identity, and recursively for $i = m-1,\ldots,0$ set $g_i^m = s_{i+1}\circ g_{i+1}^m$; thus $g_i^m = s_{i+1}\circ \cdots \circ s_m : S_m \to S_i$ is Borel measurable, as a composition of Borel maps. For $q \in S_m$,
\[
g_i^m(q)^{-1} g_{i+1}^m(q) = s_{i+1}(g_{i+1}^m(q))^{-1} g_{i+1}^m(q) \in U,
\]
so $g_i^m(q)$ and $g_{i+1}^m(q)$ are adjacent in $\Cay(\Gamma,U)$. Thus $\gamma_q = (g_0^m(q), \ldots, g_m^m(q))$ is a path of length $m$ from $1_\Gamma$ to $q$, and since $q \in S_m$ this path is a geodesic.
\end{proof}

Set $g_0^0: S_0 \to S_0$, $g_0^0(1_\Gamma) = 1_\Gamma$. For every $m \in \mathbb{N}$, fix once and for all Borel measurable maps $g_0^m, \ldots, g_m^m$ satisfying the properties stated in Lemma \ref{lemma:geodesic}. For any two $x, y \in \Gamma$ such that $\dist(x, y) = m$, set
$$
    P_{x,y} := x \gamma_{x^{-1} y} = (x g_0^m(x^{-1} y), x g_1^m(x^{-1} y), \ldots, x g_m^m(x^{-1} y)), 
$$
to be our canonical geodesic from $x$ to $y$ in $\Cay(\Gamma, U)$. In the case $x = y$, this is just a trivial path consisting only of $x$. 

\begin{lemma} \label{lemma:point_path}
    Let $r, \ell \in \mathbb{N}$, with $r \ge \ell \ge 1$. Let $c \in \Gamma$, and let $z, c_1, c_2 \in cU^{Lr}$, for some integer $L \ge 1$. Choose $x_i \in c_i U^r$ for $i=1,2$ according to the measure $\mu_{|c_iU^r} / \mu(U^r)$, independently. Then
    $$
        \Prob\bigl( \dist(z, P_{x_1,x_2}) \le \ell \bigr) \le T(\ell / r)^{p-1},
    $$
    where $T$ depends only on $p, C$ and $L$. 
\end{lemma} 
\begin{proof}
    By left-invariance of both $\mu$ and $\dist$, we may assume $c = 1_\Gamma$.
    
    Fix some $q \in U^{2(L+1)r}$, and recall that $\gamma_q = (g^m_0(q), g^m_1(q), \ldots, g^m_m(q))$, where $m = \dist(1_\Gamma,q)$, is a path from $1_\Gamma$ to $q$. Observe that $m \le 2(L+1)r$. Set 
    $$
        X_q = \left\{ x \in c_1 U^r : \dist(z, x \gamma_q) \le \ell \right\}
    $$
    where $x\gamma_q$ denotes the set $\{x g_0^m(q), \ldots, x g_m^m(q)\}$. Note that $x \in X_q$ if and only if there exists $i \in \{0, \ldots, m\}$ such that $\dist(z, x g_i^m(q)) \le \ell$, that is, $z^{-1} x g_i^m(q) \in U^\ell$. The latter is equivalent to $x \in z U^\ell g_i^m(q)^{-1}$, thus
    $$
       X_q = c_1 U^r \cap \bigcup_{i = 0}^m zU^\ell g_i^m(q)^{-1}.
    $$
    Call a subset $J \subseteq \{0,\ldots,m\}$ $\ell$-separated if $|i-j| > \ell$ for all distinct $i,j \in J$, and let $I \subseteq \{0, \ldots, m\}$ be a maximal $\ell$-separated subset, so $|I| = O(1 + m/\ell) = O(Lr/\ell)$. By maximality, for every $i \in \{0,\ldots,m\}$ there exists $j \in I$ with $|i-j|\le \ell$, that is, $\dist(g_i^m(q),g_j^m(q))\le \ell$, so
    $g_i^m(q)^{-1}g_j^m(q)\in U^\ell$,
    whence
    $g_i^m(q)^{-1}
        \in U^\ell g_j^m(q)^{-1}$, thus $zU^\ell g_i^m(q)^{-1}\subseteq zU^{2\ell}g_j^m(q)^{-1}$.
    Therefore
    $$
        X_q\subseteq \bigcup_{j\in I}zU^{2\ell}g_j^m(q)^{-1}.
    $$
    Since $\Gamma$ is unimodular, $\mu$ is also right-invariant; thus 
    \begin{equation} \label{eq:vol_Xq}
        \mu(X_q) \le |I| \mu(U^{2\ell}) \le C_0 r \ell^{p-1},
    \end{equation}
    where $C_0$ depends only on $C, L$ and $p$.

    Note that $\dist(z, P_{x_1,x_2}) \le \ell$ if and only if 
    $$
        (x_1, x_1^{-1} x_2) \in \bigcup_{m = 0}^{2(L+1)r} \bigcup_{i = 0}^{m} M_i^m =: M,
    $$
    where
    $$
        M_i^m = \left\{(x, q) \; :\;  q \in S_m, \; x \in c_1U^r, \; z^{-1} x g_i^m(q) \in U^\ell \right\}.
    $$
    Viewing $M_i^m$ as a subset of $c_1U^r \times S_m$, $M_i^m$ is Borel because $(x,q)\mapsto z^{-1}xg_i^m(q)$ is Borel and $U^\ell$ is Borel. Thus $M$ is Borel, being a finite union of such sets. Then
    \begin{align*}
        \Prob \bigl( \dist(z, P_{x_1,x_2}) \le \ell \big) &= \frac{1}{\mu(U^r)^2} \int_{x_1 \in c_1U^r} \int_{x_2 \in c_2 U^r} \mathbbm{1}_M(x_1, x_1^{-1} x_2)  \,d\mu(x_2) d\mu(x_1) \\
        &= \frac{1}{\mu(U^r)^2} \int_{x_1 \in c_1U^r} \int_{q \in x_1^{-1} c_2 U^{r}} \mathbbm{1}_M(x_1, q)  \,d\mu(q) d\mu(x_1) \\
        &\le \frac{1}{\mu(U^r)^2} \int_{x_1 \in c_1 U^r} \int_{q \in U^{2(L+1)r}} \mathbbm{1}_M(x_1, q) \,d\mu(q) d\mu(x_1),
    \end{align*}
    where the second equality follows from the change of variable $x_2 \mapsto x_1^{-1} x_2$ and the fact that $\mu$ is left-invariant. Applying the Fubini-Tonelli theorem \cite[Theorem 2.37]{Folland1999} and \eqref{eq:vol_Xq}, we get
    \begin{align*}
        \Prob \bigl( \dist(z, P_{x_1,x_2}) \le \ell \big) &\le \frac{1}{\mu(U^r)^2} \int_{q \in U^{2(L+1)r}} \int_{x_1 \in c_1 U^{r}} \mathbbm{1}_M(x_1, q) \,d\mu(x_1) d\mu(q) \\
        &= \frac{1}{\mu(U^r)^2} \int_{q \in U^{2(L+1)r}} \mu(X_q) d\mu(q) \\
        &\le C_0 \frac{\mu(U^{2(L+1)r}) r }{\mu(U^r)^2 } \; \ell^{p-1} \le T \left( \frac{\ell}{r} \right)^{p-1},
    \end{align*}
    by the polynomial growth bounds for $U^k$. Here $T$ depends only on $L, C$ and $p$.
\end{proof}

As a corollary of Lemma \ref{lemma:point_path}, we obtain an estimate on the probability that geodesics between randomly chosen elements are close to each other.

\begin{lemma} \label{lemma:path_path}
    Let $t, \ell \in \mathbb{N}$, $1 \le t \le \ell$. Let $c \in \Gamma$ and $c_1, c_2, c_3, c_4 \in cU^{L\ell}$, not necessarily distinct, for some $L \in \mathbb{N}$. From each set $c_i U^\ell$ choose an element $x_i$ according to the probability measure $\mu_{|c_i U^\ell}/\mu(U^\ell)$, independently. Then
    $$
        \Prob\bigl( \dist(P_{x_1,x_2}, P_{x_3, x_4}) \le t \bigr) \le T / \ell^{p-2},
    $$
    where $T$ only depends on $L$, $C$, $p$ and $t$.
\end{lemma}

\begin{proof}
    Fix $z_1 \in c_1 U^\ell$ and $z_2 \in c_2 U^\ell$, and let $P_{z_1, z_2} = (g_0, g_1, \ldots, g_m)$. Since $c_1, c_2 \in c U^{L\ell}$ we have $m \le 2(L+1)\ell$, and so for every $i$, $g_i \in c_1 U^{\ell + m} \subseteq c U^{3(L+1)\ell}$. By the union bound and Lemma \ref{lemma:point_path} applied with $L' = 3(L+1)$, we have
    \[
        \Prob\bigl( \dist(P_{z_1,z_2}, P_{x_3, x_4}) \le t \bigr) \le \sum_{i = 0}^m \Prob\bigl( \dist(g_i, P_{x_3, x_4}) \le t \bigr) \le (2(L+1)\ell + 1)  T' \left(\frac{t}{\ell} \right)^{p-1},
    \]
    where $T'$ is given by Lemma \ref{lemma:point_path} (in particular, $T'$ depends on $L'$, $C$ and $p$). Since $t\le \ell$, we absorb the constants and the factor $t^{p-1}$ into $T$, obtaining an upper bound $T / \ell^{p-2}$.
    The argument showing that the set 
    $$
        \{(x_1, x_2, x_3, x_4) \in c_1U^\ell \times c_2 U^\ell \times c_3 U^\ell \times c_4 U^\ell : \dist(P_{x_1, x_2}, P_{x_3, x_4}) \le t\} 
    $$
    is a Borel set in $\Gamma \times \Gamma \times \Gamma \times \Gamma$ is similar to the argument used in the proof of Lemma \ref{lemma:point_path}, thus we omit it. Since the above bound holds uniformly over $z_i \in c_i U^{\ell}$, integrating over $x_1$ and $x_2$ gives the desired upper bound.
\end{proof}

\section{Proof of Theorem \ref{thm:main}}

The proof of Theorem \ref{thm:main} is based on ideas of Gromov and Guth \cite{GG12}. 

We first choose the images $x_1, \ldots, x_n$ of the vertices in $G$ independently in a ball of radius $r$ and
join them by suitably chosen measurable geodesics $P_{x_i, x_j}$, whenever the corresponding vertices $v_i$ and $v_j$ are adjacent in $G$. Polynomial growth gives the estimate
$$
    \Prob\bigl(\dist(z,P_{x_1,x_2})\leq \ell\bigr) \lesssim \left(\frac{\ell}{r}\right)^{p-1}
$$
for a fixed point $z$, and, after averaging once more,
$$
    \Prob\bigl(\dist(P_{x_1,x_2},P_{x_3,x_4})\leq t\bigr) \lesssim_t \ell^{-(p-2)}.
$$
This second estimate concerns independent endpoints sampled in balls of radius $\ell$ with centres within $O(\ell)$ of one another.

At the coarse scale, the expected number of paths passing within
$2\ell$ of a fixed net point is $O(n(\ell/r)^{p-1})$. We take
$r\asymp n^{1/(p-1)}\ell$ to make this expectation bounded. Within
each matching the path events are independent, so a tail bound and a
union bound over the net points give a placement with maximum congestion
$O(\log n)$. We subdivide its paths and perturb the subdivision vertices
independently within distance $\ell$. Each potential collision has
probability $O_t(\ell^{-(p-2)})$, and the congestion bound gives
$O(\log n)$ neighbours in the dependency graph. The local lemma therefore
applies when $\ell^{p-2}$ is a sufficiently large multiple of $\log n$.
Taking $\ell\asymp(\log n)^{1/(p-2)}$ gives the stated diameter bound.

\begin{proof}[Proof of Theorem \ref{thm:main}]
    Without loss of generality, we may assume $\Delta \ge 2$ and $n$ is sufficiently large. Let $G^+$ be the graph obtained from $G$ by attaching a pendant edge to each vertex of $G$. If $g : G^+ \to \Cay(\Gamma, U)$ is a map such that $\dist(g(e), g(e')) \ge t$ for every two disjoint edges $e, e' \in E(G^+)$, then $g_{|G}$ is a desired $t$-thick map. Therefore, it suffices to prove the existence of such $g$ with desired diameter and volume bounds. Note that $|G^+|=2|G|$ and $\Delta(G^+)=\Delta(G)+1$. 
    
    Let $K$ be a sufficiently large constant (meaning, it is allowed to depend on all the involved parameters other than $n$), and set 
    $$
        \ell = K (\log n)^{1/(p-2)} \quad \text{ and } \quad r = K n^{1/(p-1)} \ell. 
    $$
    We may assume that $\ell$ and $r$ are sufficiently large integers since this affects all estimates by at most a constant factor, and all the inequalities hold with a large margin to accommodate this. This also applies to all other quantities used in the proof, such as $\log(n)$. 

    Let $Z \subseteq U^{4r}$ be a maximal set of $2\ell$-separated elements (that is, $\dist(z, z') > 2\ell$ for every distinct $z, z' \in Z$). In particular, this means that $zU^\ell \cap z' U^\ell = \emptyset$ for distinct $z, z' \in Z$. Recall that a maximal $\delta$-separated subset $Y$ of a set $X$ is automatically a $\delta$-net for $X$: if some $x \in X$ were at distance more than $\delta$ from every element of $Y$, then $Y \cup \{x\}$ would still be $\delta$-separated, contradicting maximality of $Y$. In particular, $Z$ is a $2\ell$-net for $U^{4r}$. More generally, if $Y \subseteq gU^R$ is $2\delta$-separated for some $g \in \Gamma$ and $R \ge \delta > 0$, then the balls $yU^\delta$, $y \in Y$, are pairwise disjoint and contained in $gU^{R+\delta}$, so left-invariance of $\mu$ gives $|Y| \le \mu(U^{R+\delta})/\mu(U^\delta)$. Applying this with $Y = Z$, $g = 1_\Gamma$, $R = 4r$, $\delta = \ell$, we conclude 
    $$
        |Z| \le \mu(U^{4r + \ell}) / \mu(U^\ell) = O_{C, K, p}\left(n^{p/(p-1)}\right).
    $$

    \medskip
    \noindent \textbf{Coarse random map.} Let $f : V(G^+) \to U^r$ where each $f(v)$ is chosen according to the normalised $\mu_{|U^r}$, independently. Fix an arbitrary orientation of every edge of $G^+$,  and orient the edges of its subdivisions consistently. For an oriented edge $e = (a, b)$, write $P_{f(e)} := P_{f(a), f(b)}$.

    \begin{claim}
        Let $z \in Z$, and let $\mathcal{E}_z$ denote the event that there are more than $2\Delta \log n$ edges $e \in E(G^+)$ such that $\dist(z, P_{f(e)}) \le 2\ell$. Then
        $$
            \Prob\bigl( \mathcal{E}_z \bigr) < 1 / |Z|.
        $$
    \end{claim} 
    \begin{proof}   
        Let $E(G^+) = E_1 \cup E_2 \cup \ldots \cup E_{2\Delta}$ be a partition of edges into matchings; that is, if $e, e' \in E_i$ are distinct, then $e \cap e' = \emptyset$. Such a partition is supplied by Vizing's theorem \cite{Vizing1964}, since $\chi'(G^+) \le \Delta(G^+) + 1 \leq \Delta + 2 \le 2\Delta$, using $\Delta \ge 2$. For each $e \in E(G^+)$, let $I_e$ be the indicator random variable for $\dist(z, P_{f(e)}) \le 2\ell$. By Lemma \ref{lemma:point_path}, with $c=1_\Gamma$ and $L=4$, we have 
        $$
            \mathbb{E}[I_e] \le T (2\ell / r)^{p-1} \le 1 / n,
        $$        
        assuming $K$ is sufficiently large with respect to $T$ and $p$ (recall that $T$ depends on neither $\ell$ nor $r$, which are functions of $n$ here, so we are allowed to choose such $K$).

        Now let $I_i = \sum_{e \in E_i} I_e$. If $\mathcal{E}_z$ happens, then for at least one $i \in \{1, \ldots, 2\Delta\}$ we have $I_i \ge \log n$. As the variables $\{I_e : e \in E_i\}$ are mutually independent, we have
        $$
            \Prob\bigl( I_i \ge \log n \bigr) \le \binom{|E_i|}{\log n} (1 / n)^{\log n} \le \left( \frac{e n}{n \log n} \right)^{\log n} < 1 / (2\Delta|Z|),
        $$
        assuming $n$ is sufficiently large. By taking a union bound over all $i$, we obtain the desired bound on the probability that $\mathcal{E}_z$ happens.
    \end{proof}

    By taking a union bound over all $z \in Z$, we conclude that, with positive probability, none of the events $\mathcal{E}_z$ happen. Let us fix one $f$ for which this is the case. 

    \medskip
    \noindent \textbf{Refining $G^+$.} For each edge $e = \{a, b\} \in E(G^+)$,  let $S_{e}$ be a maximal $4\ell$-separated subset of vertices $V(P_{f(e)}) \setminus f(e)$.  Identify a subdivision $G'$ of $G^+$ induced by the family $\{S_e : e \in E(G^+)\}$ and extend $f$ to the whole of $V(G')$ (with the new subdivision vertices being mapped to the corresponding vertices in $S_e$). A couple of observations are in order:
    \begin{itemize}
       \item if $\{x,y\} \in E(G')$ then $\dist(f(x), f(y)) \le 8\ell + 1 \le 9 \ell$, since $S_e$ is a maximal $4\ell$-separated subset of $V(P_{f(e)}) \setminus f(e)$, hence a $4\ell$-net for it;

        \item For any $z \in \Gamma$, at most one vertex $w \in S_e$ satisfies $\dist(z, w) \le 2\ell$, since $S_e$ is $4\ell$-separated. Since there are at most $2\Delta \log n$ edges $e \in E(G^+)$ with $\dist(z, P_{f(e)}) \le 2\ell$ (as $f$ was chosen so that $\mathcal{E}_z$ does not occur), each contributing at most one vertex of $S_e$ together with its two endpoints, we conclude that for each $z \in Z$ there are at most $6\Delta \log n$ vertices $w \in V(G')$ such that $\dist(z, f(w)) \le 2\ell$.  
    \end{itemize}

The purpose of the refinement is to ensure that adjacent vertices in $G'$ are mapped at distance $O(\ell)$ apart. Without this, a single edge of $G^+$ could span a geodesic of length up to $2r \gg \ell$, over which a perturbation at scale $\ell$ would have no control. The random local perturbation then independently moves each vertex within a ball of radius $\ell$, and the Lovász Local Lemma ensures that, with positive probability, all pairs of disjoint edges in $G'$ become $t$-separated. 
    
    \medskip
    \noindent \textbf{Random local perturbation.} We now construct a perturbation $g : V(G') \to \Gamma$ by sending each $w \in V(G')$ to a random vertex in $f(w) U^\ell$, chosen according to the normalised $\mu_{|f(w)U^{\ell}}$, independently. We claim that, with positive probability, for every pair of disjoint edges $e, e' \in E(G')$  we have $\dist(P_{g(e)}, P_{g(e')}) \ge t$. This implies that such a map $g$ exists, which proves the required separation claim. As $\dist(f(a), f(b)) \le 9 \ell$ for every edge $\{a,b\} \in E(G')$ and $\dist(f(x), g(x)) \le \ell$ for every $x \in V(G')$, by the construction, we conclude $\dist(g(a), g(b)) \le 11 \ell$. 
    Thus, for each endpoint $a$ of $e$,
\[
     V(P_{g(e)})\subseteq g(a)U^{11\ell}\subseteq f(a)U^{12\ell}.
\]
Since each geodesic $P_{f(h)}$ is of length at most $2r$, where $h \in E(G^+)$ is an edge in the graph before subdividing it, each vertex on it is within a distance $r$ from one of the endpoints. Therefore, for each subdivision vertex $w \in V(G') \setminus V(G^+)$ we have $f(w) \in U^{2r}$. It follows that $V(P_{g(e)})\subseteq U^{2r+12\ell}$. The entire
geometric path therefore lies in the Cayley graph ball of radius
$2r+12\ell+1$ about the identity.

    Define a relation $\sim$ on $E(G')$ as follows: $e \sim e'$ if and only if $e \cap e' = \emptyset$ and  $\dist(f(e), f(e')) \le 25\ell$.  Now, if $e \not \sim e'$ and $e \cap e' = \emptyset$, then $\dist(f(a), f(a')) > 25 \ell$ for any $a \in e$ and $a' \in e'$, and so $\dist(g(a), g(a')) > 23 \ell$. Since $V(P_{g(e)}) \subseteq g(a) U^{11 \ell}$ and $V(P_{g(e')}) \subseteq g(a') U^{11 \ell}$, as we have previously established, we have 
    $$
        \dist(P_{g(e)}, P_{g(e')}) \ge \dist( g(a)U^{11\ell}, g(a') U^{11\ell}) > \ell > t
    $$
    assuming $K > t$. Therefore, if there exists a pair of edges $e, e' \in E(G')$ such that $e \cap e' = \emptyset$ and $\dist(P_{g(e)}, P_{g(e')}) < t$, then we necessarily have $e \sim e'$. 

    For $e \sim e'$, let $\mathcal{B}_{e,e'}$ denote the event $\dist(P_{g(e)}, P_{g(e')}) < t$. We aim to show that, with positive probability, none of these bad events happen -- which then proves our result. By Lemma \ref{lemma:path_path} applied with $L = 34$, for $e \sim e'$ we have
    $$
        \Prob(\dist(P_{g(e)}, P_{g(e')}) \le t) \le T / \ell^{p-2},
    $$
    for some $T$ which does not depend on $\ell$. Let $e \sim e'$, and let $D_{e,e'}$ denote the number of events $\mathcal{B}_{h,h'}$, $h \sim h'$, such that $\mathcal{B}_{e,e'}$ and $\mathcal{B}_{h,h'}$ are not independent. We upper bound $D_{e,e'}$ as follows. If $(e \cup e') \cap (h \cup h') = \emptyset$, then the events $\mathcal{B}_{e,e'}$ and $\mathcal{B}_{h,h'}$ are independent.  Now, choose a vertex $v \in e \cup e'$ and an edge $h \in E(G')$ which contains $v$. Since $G'$ has maximum degree at most $\Delta+1$, we can choose such $v$ and $h$ in at most $8\Delta$ ways. Once $h$ is chosen, we need to count how many edges $h' \in E(G')$ satisfy $h \sim h'$. Again, choose a vertex $w \in h$ which is a  witness for $\dist(f(h), f(h')) \le 25 \ell$. We can choose $w$ in 2 ways. We now estimate the number of vertices $w' \in V(G')$ such that $\dist(f(w), f(w')) \le 25 \ell$. 
    
    Note that $f(w) U^{25 \ell} \subseteq U^{3r} \subseteq U^{4r}$, and $Z$ is a $2\ell$-net for it. Let $Z' \subseteq Z$ be a smallest $2\ell$-net for $f(w)U^{25 \ell}$. Then each $z \in Z'$ lies in $f(w)U^{27 \ell}$, and so $zU^\ell \subseteq f(w) U^{28 \ell}$. Since $Z'$ is $2\ell$-separated (being a subset of $Z$), applying the packing bound above with $Y = Z'$, $g = f(w)$, $R = 27\ell$, $\delta = \ell$ gives
    $$
        |Z'| \le \mu(U^{28\ell}) / \mu(U^{\ell}) = O_{C, p}(1).
    $$
    Since there are at most $6\Delta \log n$ vertices $w \in V(G')$  with $ f(w) \in zU^{2\ell}$, we conclude that there are at most $C_0 \log n$ choices for $w' \in V(G')$ such that $\dist(f(w), f(w')) \le 25 \ell$, for some $C_0$ which depends on $C, p$ and $\Delta$. For any choice of $w' \in V(G')$ such that $\dist(f(w), f(w')) \le 25 \ell$, we can choose the other endpoint of the edge containing $w'$ in at most $\Delta+1$ ways. Altogether, $D_{e,e'} \le D_{dep} := C'_0 \log n$ for some sufficiently large $C'_0 = C'_0(\Delta, C, p)$. Since
    $$
        4 D_{dep} T \ell^{-p+2} < 1
    $$
    for $K$ sufficiently large, the Lov\'asz Local Lemma applies and we conclude that, with positive probability, none of the bad events $\mathcal{B}_{e,e'}$ happen.
    Let us fix an instance $g$ for which this is the case.

    \medskip
    \noindent \textbf{Thickness, diameter, and volume.}
    For each $e=\{a,b\}\in E(G')$, extend $g$ over $e$ along the canonical geodesic $P_{g(a),g(b)}$. By the choice of $g$, all pairs of disjoint edges of $G'$ have images at distance at least $t$. If $e$ and $e'$ are disjoint edges of $G^+$,  then every edge in $G'$ corresponding to the subdivision of $e$ is vertex-disjoint from every edge corresponding to the subdivision of $e'$. Therefore, $t$-separation of every disjoint pair of $G'$-edges implies $\dist(g(e), g(e')) \ge t$ for every two disjoint edges $e, e' \in E(G^+)$. Hence, as observed at the beginning of the proof, the restriction of $g$ to $G$ is a $t$-thick map. It remains to verify the bounds on the diameter and on the number of vertices used by the map. 

    For every $h\in E(G^+)$, the geodesic $P_{f(h)}$ has length at most $2r$. Since $S_h$ is $4\ell$-separated, we have
    $$
        |S_h| \leq 1+\frac{2r}{4\ell}.
    $$
    From $|E(G^+)| = |E(G)| + n \le 2\Delta n$, we conclude that 
    $$
        |E(G')| =\sum_{h\in E(G^+)}\bigl(|S_h|+1\bigr) \le \frac{4nr\Delta}{\ell}.
    $$
    Because $G'$ has no isolated vertices, we have $|V(G')| \le 2|E(G')|$. For every edge $e=\{a,b\}\in E(G')$, we have already shown that
    $$
        \dist(g(a),g(b))\leq 11\ell.
    $$
    Thus the geodesic $P_{g(a),g(b)}$ contributes at most
    $11\ell$ additional vertices beyond its initial vertex. Therefore,
    writing $V_g$ for the set of vertices of $\Cay(\Gamma, U)$ used by $g$, we obtain
    $$
        |V_g| \leq |V(G')| + \sum_{\{a,b\}\in E(G')}\dist(g(a),g(b))  \le 12\ell |E(G')| = O(nr\Delta).      
    $$
    Moreover, the radius estimate established above shows that the image of
    $g$ is contained in the ball of radius \(2r+12\ell+1\) about the
    identity. Hence
    $$
        \diam(g_{|G}) \le \diam(g) \leq 4r+24\ell+2 =O(r).
    $$
    This completes the proof.
\end{proof}

\section{Proof of Theorem B}\label{sec:kb-proof-b}

We first pass from a Cayley graph to the underlying Lie group. We record
the comparison for an arbitrary generating neighbourhood, since the
loss of thickness can be read off from its inner and outer radii.
Throughout, $\overline B_d(x,r)$ denotes the closed ball.

\begin{lemma}\label{lem:kb-transfer}
Let $P$ be a connected Lie group with a left-invariant Riemannian
distance $d$, and let $U$ be a compact symmetric generating
neighbourhood of $1_P$. Choose $\rho,\lambda>0$ such that
\[
  \overline B_d(1_P,\rho)\subseteq U
  \subseteq \overline B_d(1_P,\lambda).
\]
For $x,y\in P$ we have
\[
  \rho\bigl(d_U(x,y)-1\bigr)\le d(x,y)\le\lambda d_U(x,y).
\]
Let $f\colon G\to\operatorname{Cay}(P,U)$ be a $T$-thick graph map.
Replacing its Cayley edges by minimising Riemannian segments gives a
map $g\colon G\to P$ such that, for disjoint simplices $\sigma,\tau$,
\[
  d\bigl(g(\sigma),g(\tau)\bigr)\ge\rho(T-1)-\lambda .
\]
Moreover, every point of $g(\sigma)$ is within $\lambda/2$ of a
Cayley vertex in $f(\sigma)$.
\end{lemma}

\begin{proof}
Left translations are isometries of $(P,d)$, so this homogeneous
Riemannian manifold is complete. Hopf--Rinow supplies a minimising
geodesic between any two points
\cite[Chapter~3]{CheegerEbin1975}.
A word of length $m$ gives a path of $m$ steps of $d$-length at most
$\lambda$. Conversely, a minimising geodesic from $x$ to $y$ splits into
$\lceil d(x,y)/\rho\rceil$ segments of length at most $\rho$.
Their endpoint increments belong to $U$ by left invariance. Thus
$d(x,y)\le\lambda d_U(x,y)$ and
$d_U(x,y)\le\lceil d(x,y)/\rho\rceil$.

For every Cayley edge traversed by $f$, choose a minimising segment
between its endpoints and use its reverse for the opposite traversal.
Concatenation along each edge of $G$ defines $g$, with $g=f$ on
vertices. If $z\in g(\sigma)$, choose a nearer endpoint $v$ of the
segment containing $z$, or take $v=z$ when $\sigma$ is a vertex or
its image is a single vertex. Thus $v\in f(\sigma)$ and
$d(z,v)\le\lambda/2$. For $z'\in g(\tau)$ choose $w\in f(\tau)$ in
the same way. Since $d_U(v,w)\ge T$, we obtain
\[
  d(z,z')\ge d(v,w)-d(z,v)-d(z',w)
     \ge \rho(T-1)-\lambda .\qedhere
\]
\end{proof}

\begin{lemma}\label{lem:kb-approx}
Let $Q$ be a compact polyhedron and $M$ a PL manifold
equipped with a metric $d$ inducing its topology.
If $\dim M\ge 2\dim Q+1$, then every continuous map $g\colon Q\to M$
admits, for every $\eta>0$, a PL embedding $h\colon Q\hookrightarrow M$
with $\sup_{x\in Q}d(g(x),h(x))<\eta$.
In particular, this applies to a finite graph in a smooth manifold
of dimension at least three, equipped with any
compatible metric.
\end{lemma}

\begin{proof}
If $M$ has boundary, first push $g(Q)$ into the interior along a boundary
collar. By compactness of $g(Q)$, this push can be taken to move every
point of $g(Q)$ by less than $\eta/2$. The resulting map into the
interior (or $g$ itself when $M$ has empty boundary) is closed, since
$Q$ is compact and $M$ is Hausdorff. Apply the general position theorem for maps
\cite[Theorem~5.4]{rourke_sanderson} with empty fixed subpolyhedron
and an $\eta/2$-homotopy, measured in $d$
\cite[Definition~5.1(2)]{rourke_sanderson}. The resulting PL map $h$
has singular set of dimension at most $2\dim Q-\dim M<0$.
Its singular set is therefore empty, so $h$ is injective and compactness
makes it an embedding. The final assertion follows from Whitehead's
compatible triangulation theorem \cite{whitehead40complex}.
\end{proof}

\begin{proof}[Proof of Theorem B]
Take $U=\overline B_d(1_P,1)$. This is a compact symmetric
neighbourhood of $1_P$, and subdivision of minimising geodesics gives
\[
  U^m=\overline B_d(1_P,m)\quad(m\ge1),\qquad
  d_U(x,y)=\lceil d(x,y)\rceil .
\]
In particular, $U$ generates $P$, and we may take $\rho=\lambda=1$
in Lemma~\ref{lem:kb-transfer}. The measure is normalised by
$\mu(U)=1$. Since $P$ has polynomial growth of degree $p$, it is
unimodular and there is $C\ge1$ such that
$C^{-1}m^p\le\mu(U^m)\le Cm^p$ for every integer $m\ge1$
\cite{Guivarch73}. Theorem~A applies.

Write $F(n)=n^{1/(p-1)}(\log n)^{1/(p-2)}$ and take
$T=\lceil2t\rceil+2$. By Theorem~A, there is a $T$-thick map
$f\colon G\to\operatorname{Cay}(P,U)$ with
$\operatorname{diam}(f)\le K_0F(n)$ and $|V_f|\le K_0nF(n)$,
after enlarging $K_0=K_0(P,\Delta,t)$.
Lemma~\ref{lem:kb-transfer} gives a $(T-2)$-thick map $g\colon G\to P$,
so $g$ is $2t$-thick.

We have $\dim P\ge3$. Indeed, a nonabelian two-dimensional Lie algebra
has a basis $X,Y$ satisfying $[X,Y]=Y$, which gives
$\operatorname{tr}(\operatorname{ad}X)=1$ and contradicts unimodularity.
A connected abelian Lie group of dimension at most two is a product
of a vector group and a torus, and has growth degree at most two.
By Lemma~\ref{lem:kb-approx}, there exists an embedding
$h\colon G\hookrightarrow P$ with
$\sup_{x\in G}d(g(x),h(x))<t/2$. Distances between images of
disjoint simplices decrease by at most $t$, so $h$ is $t$-thick.

Every point of $h(G)$ lies within $(1+t)/2$ of some $v\in V_f$.
Also, $d(v,w)\le d_U(v,w)\le\operatorname{diam}(f)$ for $v,w\in V_f$.
Consequently,
\[
  \operatorname{diam}(h)\le K_0F(n)+1+t,\qquad
  N_s^P(h(G))\subseteq
    \bigcup_{v\in V_f}\overline B_d\bigl(v,s+(1+t)/2\bigr).
\]
Here $h(G)$ is compact, so distances to $h(G)$ are attained.
Left invariance of $\mu$ bounds the volume of this union by
$|V_f|\,\mu\bigl(\overline B_d(1_P,s+(1+t)/2)\bigr)$.
Since $n\ge2$, increasing the constant in the statement gives both
claimed bounds.
\end{proof}

\section{Proof of Theorem C}\label{sec:kb-symmetric}

We use Theorem~B on a horosphere in the rank-one factor, together with
the Euclidean factor of the ambient space. The resulting embedding has
intrinsic thickness and volume bounds. The following lemma allows us to
read both bounds in the ambient space. The volume argument is the
packing argument used by Barrett and Hume for real hyperbolic
horospheres in \cite[Section~2]{BH}.

\begin{lemma}\label{lem:kb-homogeneous-comparison}
Let $X$ be a complete connected Riemannian manifold and let $H\subseteq X$
be a nonempty, closed, connected embedded submanifold, equipped with its
intrinsic Riemannian distance $d_H$. Suppose that a group of isometries
of $X$ preserves $H$ and acts transitively on it.
\begin{enumerate}
\item For each $R>0$ there is $T_R<\infty$ such that, for all $x,y\in H$,
\[
     d_X(x,y)\le R \quad\Longrightarrow\quad d_H(x,y)\le T_R .
\]
\item For each $R,s>0$ there is $C_{R,s}<\infty$ such that every Borel
set $A\subseteq H$ satisfies
\[
  \operatorname{vol}_X\bigl(N_R^X(A)\bigr)
   \le C_{R,s}\operatorname{vol}_H\bigl(N_s^H(A)\bigr).
\]
Here each volume is the Riemannian volume measure on the indicated
manifold.
\end{enumerate}
\end{lemma}

\begin{proof}
Fix $o\in H$. By Hopf--Rinow, the closed ball $\overline B_X(o,R)$ is
compact. Its intersection with $H$ is compact in the topology of $H$,
since $H$ is closed and embedded. Thus
\[
   T_R=\max_{h\in H\cap\overline B_X(o,R)}d_H(o,h)<\infty .
\]
An ambient isometry preserving $H$ restricts to an intrinsic isometry
of $H$. Moving $x$ to $o$ gives the first assertion.

For the second assertion we may assume $A\ne\varnothing$. Choose a maximal
subset $Z\subseteq A$ whose distinct points are at intrinsic distance
greater than $s$. Every point of $A$ is within intrinsic distance $s$ of
$Z$, while the balls $B_H(z,s/3)$, $z\in Z$, are pairwise disjoint and
lie in $N_s^H(A)$. If $x\in N_R^X(A)$, choose $a\in A$ with
$d_X(x,a)<R+s$ and $z\in Z$ with $d_H(a,z)\le s$. As
$d_X(a,z)\le d_H(a,z)$, we obtain
\[
      N_R^X(A)\subseteq\bigcup_{z\in Z} B_X(z,R+2s).
\]
By transitivity, all the ambient balls on the right have the same
volume, and all the intrinsic balls of radius $s/3$ have the same
positive volume. If $Z$ is finite, the two estimates give the assertion
with
\[
 C_{R,s}=\frac{\operatorname{vol}_X(B_X(o,R+2s))}
                  {\operatorname{vol}_H(B_H(o,s/3))}.
\]
If $Z$ is infinite, the disjoint intrinsic balls give
$\operatorname{vol}_H(N_s^H(A))=\infty$.
\end{proof}

\begin{proof}[Proof of Theorem~C]
Barrett and Hume's Theorems~1.4 and~1.5 in \cite{BH} give (1), with
the thickness $\varepsilon=\varepsilon(X,\Delta)$ supplied by their
upper bound. Their Theorem~1.7 gives the rank-one lower bounds. In
passing to the supremum in the definition of $\nu$, one can take cubic
expanders of every sufficiently large even order, since $\Delta\ge3$.

Suppose that the noncompact factor is $\mathbb H_{\mathbb R}^q$ and put
$Y=\mathbb R^r\times\mathbb H_{\mathbb R}^q$. Theorem~1.6 of \cite{BH}
gives the required $1$-thick embedding in $Y$. For $k_0\in K$ the map
$y\mapsto(k_0,y)$ is distance preserving, and for $A\subseteq Y$,
\[
    N_1^{K\times Y}(\{k_0\}\times A)\subseteq K\times N_1^Y(A).
\]
The volume bound therefore acquires at most the fixed factor
$\operatorname{vol}_K(K)$. This proves the upper bounds in (2.a) and
(2.b).

It remains to prove the upper bound in (2.c). Write
$N=\mathbb H_{\mathbb F}^q$, with $\mathbb F\ne\mathbb R$, and fix
$\xi\in\partial_\infty N$. Let $L\subset N$ be a horosphere centred at
$\xi$, and let $N_\xi$ be the nilpotent radical of the parabolic
subgroup fixing $\xi$ in $\operatorname{Isom}_0(N)$. The horospherical
decomposition identifies $L$ with an orbit on which $N_\xi$ acts simply
transitively by ambient isometries
\cite{Eberlein1996,Helgason1978}. The orbit map therefore identifies
the intrinsic Riemannian metric on $L$ with a left-invariant metric on
$N_\xi$.

Fix $k_0\in K$ and take $H=\{k_0\}\times\mathbb R^r\times L$. A
horosphere is a closed embedded level set of a smooth Busemann function
with unit gradient. Thus $H$ is closed and embedded in $X$, and
$P=\mathbb R^r\times N_\xi$ acts transitively on $H$ by ambient
isometries. Intrinsically, $H$ is isometric to $P$ with its product
left-invariant Riemannian metric.
% Optional, to retain the full-horosphere observations from the original lemma:
% The same comparison applies to $K\times\mathbb R^r\times L$, with
% $\operatorname{Isom}(K)\times P$ acting transitively. Intrinsically
% this is $K\times P$, so it is quasi-isometric to $P$ and has bounded
% geometry by Riemannian homogeneity \cite{Chavel1993,CheegerGromovTaylor1982}.

Writing $d=\dim_{\mathbb R}\mathbb F$,
the two layers of the horospherical Lie algebra have dimensions
$(q-1)d$ and $d-1$ \cite{Helgason1978,Pansu1989}. The
Bass--Guivarc'h formula \cite{Guivarch73} gives the growth degree
\[
      p=r+(q-1)d+2(d-1)=r+(q+1)d-2=r+Q.
\]
In particular $p\ge3$.

Take $T_1$ from Lemma~\ref{lem:kb-homogeneous-comparison} and apply
Theorem~B to $P$ with thickness $T_1+1$ and neighbourhood radius~$1$.
The Riemannian volume on $H$ is a Haar measure on $P$, so the unit-ball
normalization in Theorem~B changes volume by a fixed factor. We obtain a
topological embedding $f\colon G\hookrightarrow H$ of intrinsic
thickness $T_1+1$ with
\[
    \operatorname{vol}_H\bigl(N_1^H(f(G))\bigr)
    \lesssim_{X,\Delta}
    n^{p/(p-1)}(\log n)^{1/(p-2)}.
\]
The inclusion $H\hookrightarrow X$ is an embedding. If points on images
of disjoint simplices were at ambient distance at most~$1$, the first
part of the lemma would put them at intrinsic distance at most~$T_1$.
Thus the composite embedding is $1$-thick in $X$. The second part with
$R=s=1$ gives
\[
   \operatorname{vol}_X\bigl(N_1^X(f(G))\bigr)
   \le C_{1,1}\operatorname{vol}_H\bigl(N_1^H(f(G))\bigr),
\]
which proves (2.c).
\end{proof}

{\bf Acknowledgements} Both authors are funded by the New Zealand Marsden Fund. The second author thanks the first author and the University of Canterbury for generous hospitality during a research visit in which we developed the main ideas for this paper. We acknowledge the substantial use of OpenAI's ChatGPT 6.2 and Claude Sonnet 5 as interactive research and writing aids, including linguistic assistance and exploratory work such as organising arguments, drafting proofs, and testing strategies. All AI-assisted content was reviewed and substantially revised by the authors, who take full responsibility for the final statements and proofs.

\bibliographystyle{abbrv}
\bibliography{references}

\end{document}